\documentclass[11pt,a4paper,reqno]{amsart}
\usepackage[T1]{fontenc}
\usepackage{lmodern,amsmath,amssymb,enumitem,microtype,needspace}
\usepackage[textwidth=150mm,textheight=241mm,centering]{geometry}
\numberwithin{equation}{section}
\usepackage{xcolor}
\usepackage[colorlinks=true,allcolors=blue]{hyperref}
\newcommand{\stepref}[1]{\hyperlink{proofstep.\thesection.#1}{Step~(#1)}}
\newcommand{\steprefs}[2]{\hyperlink{proofstep.\thesection.#1}{Steps~(#1)} and \hyperlink{proofstep.\thesection.#2}{(#2)}}
\hypersetup{pdftitle={Noncoprime cyclic actions: A best possible bound},
 pdfauthor={Gülin Ercan and İsmail Ş. Güloğlu},pdfsubject={The nilpotent length of a group of odd order admitting a cyclic group of automorphisms}}
\newtheorem*{main}{Theorem}
\newtheorem*{conseq}{Corollary}
\newtheorem{lemma}{Lemma}[section]
\newtheorem{prop}[lemma]{Proposition}
\newcommand{\namedref}[3][]{\hyperref[#3]{#2~\ref*{#3}#1}}
\theoremstyle{definition}
\newtheorem{defn}[lemma]{Definition}
\newcommand{\F}{\mathbb F}
\newcommand{\cc}{\mathbf c}
\newcommand{\Irr}{\operatorname{Irr}}
\newcommand{\Ker}{\ker}
\newcommand{\Aut}{\operatorname{Aut}}
\newcommand{\GL}{\operatorname{GL}}
\newcommand{\wt}{\widetilde}
\newcommand{\step}[2]{\par\medskip\Needspace{4\baselineskip}\noindent
 \textit{\hypertarget{proofstep.\thesection.#1}{Step~(#1).} #2}\par\nobreak\smallskip}
\setlist[enumerate]{label=(\alph*),topsep=4pt,itemsep=2pt,parsep=0pt,leftmargin=2.1em}
\title[Noncoprime cyclic actions]{Noncoprime cyclic actions: A best possible bound}

\author[G. Ercan]{G\"ul\.{\i}n Ercan}
\address{Department of Mathematics, Middle East Technical University,
  06800 Ankara, Turkey}
\email[Corresponding author]{ercan@metu.edu.tr}

\author[\.{I}. \c{S}. G\"ulo\u{g}lu]{\.{I}sma\.{\i}l \c{S}. G\"ulo\u{g}lu}
\address{Department of Mathematics, Do\u{g}u\c{s} University,
  Istanbul, Turkey}
\email{iguloglu@dogus.edu.tr}

\subjclass[2020]{Primary 20D45; Secondary 20D10, 20C15}

\begin{document}
\raggedbottom
\begin{abstract}
Let a finite cyclic group $A$ act on a finite group $G$ of odd order.
We prove that $h(G)\leq\ell(A)+\cc(G;A)$, where $h(G)$ is the Fitting height of $G$,
$\ell(A)$ counts the prime divisors of $|A|$ with multiplicity and $\cc(G;A)$ counts the
factors in an $A$-composition series of $G$ on which $A$ acts trivially.
In particular, $h(G)\leq\ell(A)$ if $C_G(A)=1$.
Both bounds are best possible.
\end{abstract}

\maketitle

\section{Introduction}
Let $A$ be a cyclic group acting by automorphisms on a finite solvable
group $G$ with $C_G(A)=1$. It has long been conjectured that
$h(G)\leq\ell(A)$,
where $h(G)$ is the Fitting height of $G$ and $\ell(A)$ is the number
of prime divisors of $|A|$ counted with multiplicity. We prove this
conjecture when $G$ is of odd order.

As $A$ is a Carter subgroup of the semidirect product $GA$, a theorem
of Dade \cite{Dade} gives an exponential bound for $h(G)$ in terms of
$\ell(A)$. Jabara \cite{Jabara} obtained the bound $7\ell(A)^2$.
For $G$ of odd order the bound $2\ell(A)$ proposed in \cite{EG}
remained open in view of the errors pointed out in our corrigendum
\cite{corr}.

For an arbitrary finite group $A$ acting coprimely on $G$ with
$C_G(A)=1$, Turull and Yang \cite{TY} have recently shown that
$h(G)$ is at most the length of a longest chain of subgroups of $A$.
For solvable $A$ this length is $\ell(A)$. Allowing fixed points,
Turull \cite[\hyperlink{cite.T84}{Corollary~3.2}]{T84} proved that
$h(G)\leq 2\ell(A)+h(C_G(A))$ for solvable $A$ acting coprimely on $G$.

In the absence of coprimeness, fixed points in a quotient of $G$ need
not be images of fixed points in $G$. We use the fixing size $\cc(G;A)$ introduced in \cite{EG}, that is,
the number of factors in an $A$-composition series of $G$ on which
$A$ acts trivially. In the coprime case $\cc(G;A)=\ell(C_G(A))$
by \cite[\S2]{fix}.

Pursuing the new ideas of Turull and Yang in \cite{TY}, we prove the
following \hyperref[thm:main]{theorem}.

\begin{main}\phantomsection\label{thm:main}
Let $A$ be a finite cyclic group acting on a finite group $G$ of odd order. Then
\[
                           h(G)\leq \ell(A)+\cc(G;A).
\]
\end{main}

Thus we replace $2\ell(A)$ by $\ell(A)$ in the bound stated in
\cite{EG} and dispense with the assumption that $A$ normalizes a
Sylow system of $G$. 

For cyclic $A$, $C_G(A)=1$ implies $\cc(G;A)=0$ by
\cite[\hyperlink{cite.fix}{Introduction}]{fix}. Hence we have the following \hyperref[cor:main]{corollary}.

\begin{conseq}\phantomsection\label{cor:main}
Let a finite cyclic group $A$ act on a finite group $G$ of odd order. If $C_G(A)=1$, then $h(G)\leq\ell(A)$.
\end{conseq}

The \hyperref[ex:sharp]{example} following the proof shows that both
bounds are attained for each $\ell(A)\geq 2$ even when
$\pi(A)=\pi(G)=\{3,7\}$.

To avoid the choice of $A$-invariant complements, we work in the quotients
$G/T_i$, where $T_i=F_{h-i}(G)$ and $h=h(G)$. For $1\leq i\leq h$ we choose
an $A$-invariant normal $p_i$-subgroup $P_i=S_i/T_i$ of $G/T_i$ as in
\namedref{Lemma}{tower}. Put $U_i=P_i/[P_i,T_{i-1}]$. Then $P_{i-1}$ acts
on $U_i$ for $i>1$. By \namedref{Lemma}{transfer}, we may replace a nonzero
linear functional $v$ on $P_i/\Phi(P_i)$ by a nonzero linear functional
on $U_i$ without decreasing $\min_{x\in G}\ell(C_A(v^x))$.

\medskip
\noindent
All groups are finite. Groups of odd order are solvable by \cite{FT}.
When $H$ acts on a group $X$ by automorphisms, we regard $H/C_H(X)$ as a subgroup of $\Aut(X)$.
For a $p$-group $P$ we write $\wt P=P/\Phi(P)$ and denote its dual
over $\F_p$ by $\wt P^*$. Recall that if $A$ acts on an elementary
abelian $p$-group $U$, then
\begin{equation}\label{dualfixed}
 C_{U^*}(A)=\{f\in U^*:f([U,A])=0\},
\end{equation}
since $f^a(u)=f(u^{a^{-1}})$ for all $u\in U$ and $a\in A$.
For any field extension $K$ of $\F_p$, we have
\[
 C_{U^*\otimes_{\F_p}K}(A)=C_{U^*}(A)\otimes_{\F_p}K.
\]

\section{Existence of regular orbits}
For a group $A$ acting on a set we write $N_A(\Delta)$ and $C_A(\Delta)$
for the setwise and pointwise stabilizers of a subset $\Delta$.

\begin{lemma}\label{aff}
Let a cyclic group $A$ act on a finite $\F_p$-space $X$ by maps
$x\mapsto L_a(x)+d_a$, where $L_a\in\GL(X)$ and $d_a\in X$ for $a\in A$. Then $C_A(x)=C_A(X)$ for some $x\in X$.

Suppose further that $p$ is odd, $p\nmid |A|$ and $f:X\to\F_p$ is a nonzero function with bilinear polar form
$B(x,y)=f(x+y)-f(x)-f(y)+f(0)$.
If $f(x)=0$ whenever $C_A(x)=C_A(X)$, then $p=3$ and $B$ has rank one.
\end{lemma}

\begin{proof}
By Giudici, Praeger and Spiga \cite[\hyperlink{cite.GPS}{Theorem~4.2}]{GPS}, a generator
of $A/C_A(X)\leq\mathrm{AGL}(X)$ has a cycle of length
$|A:C_A(X)|$. Thus $C_A(x)=C_A(X)$ for any point $x$ on this cycle.

Suppose now that $p$ is odd and $p\nmid |A|$. For $w\in X$ put
$b=|A|^{-1}\sum_{a\in A}w^a$. Then $b$ is fixed by $A$ and
$x^a-b=L_a(x-b)$. In the coordinates $x-b$ the action is linear;
replacing $f$ by $x\mapsto f(b+x)$ leaves $B$ unchanged. Write
$
 X=C_X(A)\oplus X_1\oplus\cdots\oplus X_n,
$
where the $X_i$ are the nontrivial homogeneous components of $X$.
Let $V$ be an irreducible summand of $X_i$. Since $A$ is abelian,
$C_V(a)$ is an $A$-submodule of $V$ for every $a\in A$. Hence, by
irreducibility, $C_V(a)=0$ or $C_V(a)=V$. As the irreducible
summands of $X_i$ are isomorphic, it follows that
$C_A(x_i)=C_A(X_i)$ for every $0\ne x_i\in X_i$.

Choose a basis of each summand in the given
decomposition and
denote one coordinate of $X_i$ by $t_i$. If $t_i\ne0$ for every $i$,
then $C_A(x)=\bigcap_{i=1}^n C_A(X_i)=C_A(X)$, and so $f(x)=0$.
Since $f(x)-f(0)-\frac12 B(x,x)$ is linear, $f$ has total degree
at most two. Apply Alon's theorem \cite[\hyperlink{cite.Alon}{Theorem~1.1}]{Alon} with
$\F_p^\times$ for each $t_i$ and $\F_p$ for all other coordinates.
The corresponding polynomials have degrees $p-1$ and $p$, respectively.
As $f\ne0$, the degree bound in that theorem gives $p=3$ and
$
 f(x)=\sum_{i=1}^n c_i(1-t_i^2),\,\,c_i\in\F_3.
$
If $\dim X_i>1$, choose $0\ne x_i\in X_i$ with $t_i=0$ and take
$t_j=1$ for $j\ne i$. Then $C_A(x)=C_A(X)$ as above, and so $c_i=f(x)=0$.

Since $A$ is cyclic and $|\F_3^\times|=2$, there is at most one
nontrivial one-dimensional homogeneous component. Hence
$f(x)=c(1-t_i^2)$ for some $i$ and $c\ne0$. Thus
$B(x,y)=c\,t_i(x)t_i(y)$ has rank one.
\end{proof}

\begin{lemma}\label{three}
Let $E$ be an elementary abelian $3$-group and let $Q$ be a $3'$-subgroup of $\Aut(E)$ of odd order such that $C_E(Q)=1$. If $a\in N_{\Aut(E)}(Q)$ has odd order, then $|[E,a]|\ne3$.
\end{lemma}
\begin{proof}
Suppose $|[E,a]|=3$. Since $[E,a]$ is $a$-invariant of order three
and $a$ has odd order, we have $[E,a,a]=1$, and hence $(a-1)^2=0$. The group $L=Q\langle a\rangle$ is solvable of odd order.
By \cite[\hyperlink{cite.FT}{Lemma~7.1}]{FT}, $a\in O_3(L)$. As $Q\unlhd L$ is a $3'$-group,
$[Q,a]=1$. Thus $Q$ normalizes $[E,a]$ and permutes its two
nonidentity elements. Since $|Q|$ is odd, $Q$ has no orbit of
length two and hence fixes both elements. Thus $|C_{[E,a]}(Q)|=3$,
contrary to $C_E(Q)=1$.
\end{proof}

\begin{prop}\label{orbit}
Let $PA$ be a finite group acting on a set $\Omega$, where $P\unlhd PA$ is a $p$-group of exponent $p$ and of class at most two, $p$ is odd and $A$ is cyclic. If $P$ is nonabelian and $p=3$, assume further that there is a $3'$-subgroup
$Q$ of $\Aut(P)$ of odd order such that $[P,Q]Z(P)=P$, $[P',Q]=1$
and $A$ normalizes $Q/C_Q(P/Z(P))$ in $\Aut(P/Z(P))$. Then for each $v\in\Omega$ there exists $x\in P$ such that
$C_A(v^x)=C_A(v^P)$.
\end{prop}

\begin{proof}
Put $I=N_A(v^P)$, $C=C_A(v^P)$, $L=C_P(v)$ and $Z=P'$.
Since $P\unlhd PA$, every element of $A$ fixing a point of $v^P$
belongs to $I$. For $a\in I$ choose $d_a\in P$ with $v^a=v^{d_a}$.
Then $L^a=L^{d_a}$, and so $I$ normalizes $LZ$ and $L\cap Z$ as
$LZ\unlhd P$ and $Z\leq Z(P)$.
Since $LxZ=LZx=xLZ$, we may identify $X=P/LZ$ with the set of
$Z$-orbits on $v^P$ via $\bar x=xLZ\mapsto\Delta_x=(v^x)^Z$.
As $(v^x)^a=v^{d_ax^a}$, $a$ acts on $X$ by
$\bar x\mapsto\overline{d_ax^a}$.

On each such orbit $\Delta$, $Z_0=Z/(L\cap Z)$ acts regularly
since $C_Z(v^x)=L\cap Z$. Choose $w\in\Delta$ and identify $w^z$
with $z\in Z_0$. Then $a\in N_I(\Delta)$ acts by $z\mapsto z_a z^a$,
where $w^a=w^{z_a}$. In particular $C_I(\Delta)$ centralizes $Z_0$.
By \namedref{Lemma}{aff} applied to $N_I(\Delta)$ on $\Delta$,
there exists $u\in\Delta$ with $C_A(u)=C_{N_I(\Delta)}(u)=C_I(\Delta)$.
Suppose the assertion is false. Then $C_I(\Delta)>C$ for every $\Delta$.

By \namedref{Lemma}{aff} applied to $I$ on $X$, choose $\Delta_0$
with $N_I(\Delta_0)=C_I(X)$. Put $D=I_{p'}$ and consider all $\Delta$
with $N_D(\Delta)=C_D(X)$, including $\Delta_0$.
Each $a\in C_D(\Delta)$ fixes $X$ pointwise and centralizes $Z_0$.
Thus $a$ acts by translations on every $Z$-orbit and, being a
$p'$-element, belongs to $C$. Hence the groups $C_I(\Delta)/C$
are nontrivial $p$-subgroups of the cyclic group $I/C$ and all
contain its unique subgroup $\langle kC\rangle$ of order $p$,
where $k\in I_p$. In particular $k\in C_I(\Delta_0)\leq C_I(X)$
and $k$ centralizes $Z_0$.

Put $d=d_k$ and $\delta(x)=x^kx^{-1}$. As $k$ fixes $X$ pointwise,
$d,\delta(x)\in LZ$. The translation induced by $k$ on $\Delta_x$
is $d\delta(x)L\in LZ/L\simeq Z_0$. Indeed, if $d\delta(x)=lz$
with $l\in L$ and $z\in Z$, then $(v^x)^k=v^{lzx}=(v^x)^z$.
Since $k$ centralizes $Z_0$, the translation $d\delta(x)L$ depends
only on $\Delta_x$.
Since $k\notin C$, some translation is nontrivial. Thus $P$ is
nonabelian and we may choose a homomorphism $\mu:LZ/L\to\F_p^+$
such that $f(\bar x)=\mu(d\delta(x)L)$ is nonzero.
By the choice of $k$, $f(\bar x)=0$ whenever $C_D(\bar x)=C_D(X)$.
Since $P$ has class two, $\delta(xy)=\delta(x)\delta(y)[x,\delta(y)]$.
Hence
\[
 f(\bar x\bar y)-f(\bar x)-f(\bar y)+f(\bar1)=\mu([x,\delta(y)]L).
\]
This is bilinear since $\delta$ is a homomorphism modulo $Z$.
Applying \namedref{Lemma}{aff} to $D$ on $X$ gives $p=3$ and a
radical of index three.

Put $Z_1=\{z\in Z:\mu(zL)=0\}$ and $R/Z_1=Z(P/Z_1)$.
Both $k$ and $Q$ normalize $Z_1$ and hence $R$, since $k$ centralizes
$Z_0$ and $Q$ centralizes $Z$. The inverse image of the radical in $P$
is $\{y:\delta(y)\in R\}$. Thus on $E=P/R$ we have
$|[E,k]|=|E:C_E(k)|=3$. Since $Z(P)\leq R$, we have $[E,Q]=E$
by hypothesis, whence $C_E(Q)=1$ by coprime action.
As $k$ normalizes $Q/C_Q(P/Z(P))$ and $R/Z(P)$, it normalizes
$Q/C_Q(E)$ in $\Aut(E)$. This contradicts \namedref{Lemma}{three}.
\end{proof}

\section{Characters of extraspecial groups}
We follow the character notation of Isaacs \cite{Isaacs}. Let $P$ be extraspecial of exponent $p$, with $p$ odd, and put $Z=Z(P)$.
Commutation defines a nondegenerate alternating form on $P/Z$
with values in $Z$. By the Baer trick
\cite[\hyperlink{cite.IsaacsFG}{Lemma~4.37}]{IsaacsFG}, the operation
$x+y=xy[x,y]^{-1/2}$ makes $P$ an $\F_p$-space on which $\Aut(P)$
acts linearly. Write $(P,+)=U\oplus Z$ and let $\pi(u+z)=u$. Suppose that $A$ acts on $P$ centralizing $Z$. For $a\in A$ put
$
 (u+z)^{a^\ast}=\pi(u^a)+z\,\,(u\in U,\ z\in Z).
$
Thus $a\mapsto a^\ast$ gives the induced action of $A$ on
$U\simeq P/Z$ and the trivial action on $Z$. Since this action
preserves addition and commutators, it also preserves multiplication.

\begin{lemma}\label{change}
Let a cyclic group $A$ act on $P$ centralizing $Z$, and let
$\theta\in\Irr(P)$ be faithful. Suppose that, for the action
$a\mapsto a^\ast$, the restriction to $A$ of some extension of
$\theta$ to $P\rtimes A$ contains the regular character $\rho_A$.
Then every extension of $\theta$ for the given action has this property.
\end{lemma}

\begin{proof}
We follow an idea of Beglaryan and Zalesskii
\cite[\hyperlink{cite.BZ}{Lemmas~4 and~5}]{BZ}.
We proceed by induction on $|A|$. Write $A=\langle a\rangle$ and
$\theta_Z=\theta(1)\lambda$. Let $\chi_0$ be the extension in the
hypothesis and $\chi$ any extension for the given action.
Put $W=\{x^a-x:x\in P\}$.

Suppose first that $W\cap Z=0$. Extending a basis of $W\oplus Z$,
we obtain an additive complement to $Z$ containing $W$, necessarily
$A$-invariant. All $|P:Z|$ additive complements
are conjugate under $P$, since $U^x=U$ implies
$[u,x]=u^x-u\in U\cap Z=\{0\}$ for every $u\in U$ and hence $x\in Z$.
Conjugating such an invariant complement to $U$ leaves the action
on $P/Z$ unchanged. The resulting action therefore agrees with
$a\mapsto a^\ast$ on both $U$ and $Z$. Hence $\chi_A=\xi(\chi_0)_A$
for some $\xi\in\Irr(A)$, as required.

Otherwise $x^a=xz$ for some $x\in P$ and $1\ne z\in Z$.
Then $a^x=az^{-1}$, and so $p\mid |A|$. Put $B=\langle a^p\rangle$.
Since $(\chi_0)_B$ contains $\rho_B$, so does
$\chi_B$ by induction. Now $(a^i)^x=a^iz^{-i}$ for all $i$, whence
$\chi_A=\eta\chi_A$, where $\eta\in\Irr(A)$ is given by
$\eta(a)=\lambda(z^{-1})$. As $\lambda$ is faithful, $\Ker\eta=B$.
Thus every $\beta\in\Irr(B)$ has an extension $\gamma$ occurring
in $\chi_A$, and all its extensions $\gamma\eta^i$, $0\leq i<p$,
occur in $\chi_A$ as well.
\end{proof}

For the rest of this section let $T$ be extraspecial of exponent $p$,
$p$ odd, and put $Z=Z(T)$ and $E=T/Z$. Let a cyclic group $D$ act
on $T$ centralizing $Z$ and acting faithfully on $E$. Fix a faithful
$\theta\in\Irr(T)$ and write $\theta_Z=\theta(1)\lambda$.
Put $\omega=\widehat\theta_D$, where $\widehat\theta$ is an extension
of $\theta$ to $T\rtimes D$. By \namedref{Lemma}{change}, if $\omega$
does not contain $\rho_D$, no extension for the action defined by
$a^\ast$, $a\in D$, contains $\rho_D$ on restriction to $D$.
We may therefore work with this action, retaining the notation
$\omega$, and identify $E$ with a $D$-invariant additive complement to $Z$.

Let $B\leq D$ and let $L$ be a nonzero nondegenerate $B$-invariant
subspace of $E$. Denote its inverse image in $T$ by $T_L$.
Put $K=C_B(L)$. Since $T_L=LZ$ and $B$ centralizes $Z$,
$K$ centralizes $T_L$. The unique irreducible
character of $T_L$ lying over $\lambda$ is $B$-invariant and hence
extends to $T_L\rtimes(B/K)$ by
\cite[\hyperlink{cite.Isaacs}{Corollary~11.22}]{Isaacs}.
Denote the restriction of such an extension to $B/K$ by $\omega_{L,B}$
and regard it also as a character of $B$. Put $\omega_{0,B}=1_B$
and take $\omega_{E,D}=\omega$.

Let $Y=L\oplus M$, where $M$ is nondegenerate, $B$-invariant and
perpendicular to $L$.
For $M\ne0$ we have $T_Y=T_LT_M$, $[T_L,T_M]=1$ and $T_L\cap T_M=Z$.
The tensor product of the two representations therefore gives an
extension to $T_Y\rtimes B$, since $(z,z^{-1})$ acts trivially
for every $z\in Z$.
Thus $\omega_{Y,B}=\xi\,\omega_{L,B}\omega_{M,B}$ for some
$\xi\in\Irr(B)$ by Gallagher's theorem
\cite[\hyperlink{cite.Isaacs}{Corollary~6.17}]{Isaacs}.
As $(\omega_{M,B})_K$ and $\omega_{M,K}$ also differ by a linear
character of $K$, it follows that
\begin{equation}\label{regularproduct}
 \rho_{B/K}\leq\omega_{L,B}\quad\hbox{and}\quad
 \rho_K\leq\omega_{M,K}\quad\Longrightarrow\quad
 \rho_B\leq\omega_{Y,B}.
\end{equation}
Indeed, $\rho_{B/K}\,\omega_{M,B}=((\omega_{M,B})_K)^B$
and $\xi\rho_B=\rho_B$. Here $\alpha\leq\beta$ means that $\beta-\alpha$
is a character or zero.

\begin{lemma}\label{mixed}
Suppose that $\omega$ does not contain $\rho_D$. If $p\mid |D|$,
let $u\in D$ have order $p$. Then one of the following holds.
\begin{enumerate}
\item $p\mid |D|$ and $[E,u,u]=1$.
\item There exist a nonidentity $p'$-subgroup $C$ of $D$ and a
nondegenerate $C$-invariant subspace $Y$ of $E$ such that
$[Y^\perp,C]=1$, $C_C(Y)=1$ and $\omega_{Y,C}$ does not contain
$\rho_C$.
\end{enumerate}
\end{lemma}
\begin{proof}
Clearly $D\ne1$. If $p\nmid |D|$, take $C=D$ and $Y=E$.
Suppose then that $p\mid |D|$ and $[E,u,u]\ne1$. Put $B=D_{p'}$.

Decompose $E$ into homogeneous components for $B$ over $\F_p$,
grouping each with its dual if distinct. The resulting summands
are mutually perpendicular, nondegenerate and $D$-invariant.
Choose one, say $L$, with $[L,u,u]\ne1$ and put $K=C_D(L)$.
Since $u\notin K$ and $D$ is cyclic, $K\leq B$.
The irreducible $B$-constituents of $L$ have the same kernel,
and so every $1\ne c\in B/K$ acts fixed-point-freely on $L$.

We show that $\omega_{L,D}$ contains $\rho_{D/K}$. Identify $D_p$
with its image in $D/K$. Put $M=[L,u]$ and $R=M\cap C_L(u)$.
As the orthogonal complement of $M$ in $L$ is $C_L(u)$,
we have $R\leq M\leq R^\perp$. Since $[M,u]\ne1$ and $D_p$ is
a $p$-group, we may choose
\[
 1\ne w=[y,u]\in C_{[M,u]}(D_p),\qquad y\in M.
\]
In particular $w\in R$. If $|D_p|>p$, take $b\in D_p$ with $b^p=u$.
In the additive group of $L$ we have
$[y,b,u]=[y,u,b]=[w,b]=1$, and so $[y,b]\in R$.
Hence $w=[y,b^p]\equiv[y,b]^p=1\pmod{[R,b]}$, and so $w\in[R,b]$.

In $T_L$ the inverse image of $R$ is the abelian group $H=R\times Z$.
Also $y$ centralizes $H$ and $y^u=y+w=yw$, since $y\in R^\perp$.
Choose $\mu\in\Irr(H)$ lying over $\lambda$ with $\mu(w)\ne1$.
We claim that $C_{D/K}(\mu)=\langle u\rangle$. Indeed, $u$ centralizes
$H$, whereas $[R,c]=R$ for $1\ne c\in B/K$, and so $C_{B/K}(\mu)=1$.
If $|D_p|>p$, then $b$ does not fix $\mu$ since $w\in[R,b]$.
As $\langle b\rangle$ is the unique subgroup of order $p^2$ in
$D_p$ in this case, the claim follows.

Let $V$ afford the extension defining $\omega_{L,D}$ and let $\eta$
be its character on $T_L$. Since $\eta$ is zero outside $Z$, we have
$[\eta_H,\mu]=\eta(1)/|H:Z|>0$. Thus $V_\mu\ne0$.
As $y$ centralizes $H$, it leaves $V_\mu$ invariant. Now
$u^y=uw^{-1}$, and so the matrix of $u$ on $V_\mu$ is similar
to $\mu(w)^{-1}$ times itself. Since $\mu(w)$ has order $p$,
all $p$-th roots of unity occur as eigenvalues of $u$ on $V_\mu$.
The translates of $V_\mu$ by a right transversal for $\langle u\rangle$
in $D/K$ lie in distinct $H$-homogeneous components. Their direct
sum therefore affords a character containing
$(\rho_{\langle u\rangle})^{D/K}=\rho_{D/K}$.

Put $C=K$ and $Y=L^\perp$. By \eqref{regularproduct},
$\omega_{Y,C}$ does not contain $\rho_C$. Hence $C\ne1$.
As $C$ centralizes $L$ and acts faithfully on $E$, we have
$C_C(Y)=1$. This proves \hyperref[mixed]{(b)}.
\end{proof}

Let $q\ne p$ be an odd prime and let $Q\leq\Aut(E)$ be a $q$-group
of class at most two and exponent dividing $q$. Suppose that $Q$
preserves the commutator form, $C_E(Q)=0$ and $D\leq N_{\Aut(E)}(Q)$.
We extend the field to $\overline{\F}_p$ when considering the $Q$-homogeneous
components of $E$, retaining the notation $E$. No irreducible constituent
$V$ is self-dual. Indeed, $V$ is nontrivial and $Z(Q/C_Q(V))$ contains
a nonidentity scalar of odd order. Thus the homogeneous components occur
in distinct dual pairs, paired nondegenerately by commutation.

\begin{lemma}\label{torus}
Suppose that \namedref[(b)]{Lemma}{mixed} holds.
Then $Q$ has a linear constituent on $E$ over $\overline{\F}_p$ and
$p^e+1$ divides
$|C_D(Q)|$ for some $1\le e\le\tfrac12\dim E$.
\end{lemma}

\begin{proof}
Choose $C,Y$ as in \namedref[(b)]{Lemma}{mixed} with $|Y|$ minimal.
We do not assume that $Q$ normalizes $Y$.

Group the irreducible $\F_p C$-summands of $Y$ according to their
kernels. The resulting sums $L_1,\ldots,L_t$ are mutually perpendicular
since dual modules have the same kernel. Hence each $L_i$ is
nondegenerate. Put
\[
 K_i=C_C(L_i),\qquad d_i=|C:K_i|,\qquad
 \dim L_i=2e_i,\qquad Y_i=Y\cap L_i^\perp .
\]
\step{1}{We have $d_i=p^{e_i}+1$ and $L_i$ is irreducible over $\F_p$ for each $i$.}
If $\omega_{L_i,C}$ contains $\rho_{C/K_i}$, then
$\omega_{Y_i,K_i}$ does not contain $\rho_{K_i}$ by
\eqref{regularproduct} applied to $Y=L_i\oplus Y_i$. Hence $K_i\ne1$.
But $K_i$ centralizes $Y_i^\perp=L_i\oplus Y^\perp$ and
$C_{K_i}(Y_i)=C_C(Y)=1$. Thus $K_i,Y_i$ satisfy
\namedref[(b)]{Lemma}{mixed}, contrary to minimality.

Fix $i$ and put $\psi=\omega_{L_i,C}$, $d=d_i$ and
$n=\psi(1)=p^{e_i}$. Let $\mathcal X$ afford the extension defining
$\psi$. The elements of $L_i$ in the chosen additive complement
form a $C$-invariant transversal for $Z$ in $T_{L_i}$. The $n^2$
matrices $\mathcal X(t)$, $t\in L_i$, form a basis of
$\mathrm M_n(\mathbb C)$, since
\[
 \operatorname{tr}\big(\mathcal X(t)\mathcal X(v)^{-1}\big)
 =n\delta_{tv}\qquad(t,v\in L_i).
\]
Every $1\ne c\in C/K_i$ acts fixed-point-freely on $L_i$.
Hence conjugation by $\mathcal X(c)$ permutes the above basis
fixing only the identity matrix. Its trace is therefore
$\psi(c)\psi(c^{-1})=|\psi(c)|^2=1$.

Since $C/K_i$ is cyclic and $\psi$ does not contain $\rho_{C/K_i}$,
we have $[\psi,\gamma]=0$ for some $\gamma\in\Irr(C/K_i)$. Thus
\[
 n=\left|\sum_{1\ne c\in C/K_i}\psi(c)\overline{\gamma(c)}\right|
 \le d-1.
\]
On the other hand, $[\psi,\psi]\ge n$ since all constituents are
linear. Hence $n^2-1=d([\psi,\psi]-1)\ge d(n-1)$, and so $d\le n+1$.
This proves $d_i=p^{e_i}+1$.

Every eigenvalue of a generator of $C/K_i$ on $L_i$ has order $d_i$.
As the order of $p$ modulo $d_i$ divides $2e_i$ and exceeds $e_i$,
it is $2e_i$. Hence $L_i$ is irreducible over $\F_p$.
The $e_i$ are distinct since the $K_i$ are distinct subgroups of
the cyclic group $C$.

\step{2}{Let $e=e_1$ be maximal and put $L=L_1$. There exists $w\in C$
with $[E,w]=L$ stabilizing every $Q$-homogeneous component.}
Suppose first that $e>1$. By Zsigmondy's theorem \cite{Zsig}, there
is a prime $r$ with $\operatorname{ord}_r(p)=2e$, since $p$ is odd
and $2e\ge4$. Then $r\ge2e+1$ and $r$ divides $p^e+1$ but none of
the other $d_i$. Choose $w\in C$ of order $r$. Then $w$ centralizes
$L^\perp$ and acts fixed-point-freely on $L$, since $C_C(Y)=1$.
Hence $[E,w]=L$. If $\alpha$ is an eigenvalue of $w$ on $L$, then
$|\alpha|=r$ and the $2e$ eigenvalues on $L$ are
$
 \alpha,\ \alpha^p,\ \ldots,\ \alpha^{p^{2e-1}},
$
all distinct since $\operatorname{ord}_r(p)=2e$.

In a cycle of $m$ components of dimension $f$, a fixed vector
is determined by its component in any one of them. Thus the cycle
contributes at least $(m-1)f$ to $\dim[E,w]$. If $m>1$ is odd,
the dual components form a disjoint cycle, since duality is a
fixed-point-free involution commuting with $w$. Here $m=r$ for
any moved component, whence $2e\ge2(r-1)$, a contradiction.

Suppose next that $e=1$. Then $Y=L$. A generator $w$ of $C$ has
just two eigenvalues different from $1$, namely $\zeta,\zeta^{-1}$
of order $p+1$. Suppose $w$ permutes $m>1$ components cyclically
and let $S$ be their sum. By the preceding paragraph, $m$ is even.
If $w$ fixed a nonzero vector in $S$, changing the signs of its
alternate components would give an eigenvector for $-1$, which is
impossible. Thus $S=[S,w]\leq L$ over the splitting field.
It follows that $S=L$ and $m=2$. As $w$ interchanges two lines
in $L$, its trace there is zero. Hence $\zeta+\zeta^{-1}=0$,
and so $p+1=4$. Now $Q$ leaves $L$ invariant over $\F_3$,
contrary to $C_E(Q)=0$ since $q\nmid|\GL_2(3)|$.

\step{3}{The element $w$ centralizes $Q$.}
Suppose otherwise. By \stepref{2} there is a $Q$-homogeneous
component $U$ such that $b=w|_U$ does not centralize $X=Q/C_Q(U)$.
Put $n=\dim U$ and $l=\dim[U,b]$. The component dual to $U$ makes
the same contribution to $\dim[E,w]$, and so $1\leq l\leq e$.

By homogeneity $Z(X)$ acts by scalars. Thus $X$ is nonabelian,
$|Z(X)|=q$ and $X'=Z(X)=\Phi(X)$. In particular $X$ is extraspecial.
Conjugation by $g\in X$ sends $x\in X$ to $x[x,g]$, a scalar multiple
of $x$. Two such matrices afford the same linear character of $X$
under conjugation precisely when they lie in the same coset of
$Z(X)$. Hence representatives of distinct cosets are linearly
independent in $\operatorname{End}(U)$ and
$q^2\leq|X:Z(X)|\leq n^2$.

Choose $x\in X$ with $[x,b]\ne1$. Since
$xb^i-b^ix=x(b^i-1)-(b^i-1)x$, we have
\[
 \operatorname{rank}([x,b^i]-1)=\operatorname{rank}(xb^i-b^ix)
 \leq 2l.
\]
Suppose $l=1$. By \stepref{2}, $b$ has just one eigenvalue
$\zeta\ne1$, of order $|w|\geq4$. Hence $b^i$ and $b$ have the
same eigenspaces for $0<i<|w|$, and so $[x,b^i]\ne1$.
As $2<n$, the rank bound shows that $[x,b^i]$ is not scalar.
Thus the $|w|$ conjugates of $x$ under $\langle b\rangle$ lie in
distinct cosets of $Z(X)$ and are linearly independent. But
conjugation by $b$ on $\operatorname{End}(U)$ is diagonalizable
with eigenvalues $1,\zeta,\zeta^{-1}$. All these conjugates therefore
lie in the space spanned by the three corresponding components
of $x$, a contradiction.

Thus $e\ge l>1$ and $|b|=|w|=r$. Suppose $r=q$. As $Q'$ acts by scalars on each
$Q$-homogeneous component, $w$ centralizes $Q'$, and so $Q'$ leaves
$L=[E,w]$ invariant over $\F_p$. Since $X$ is nonabelian, some $z\in Q'$ acts
on $U$ as a scalar $\alpha\ne1$. Thus $z$ acts as $\alpha$ on
$[U,b]\leq L$. But $\alpha$ has degree $\operatorname{ord}_q(p)=2e$
over $\F_p$, and so has multiplicity one on the $2e$-dimensional
space $L$, contrary to $l>1$. Hence $r\ne q$.

Put $\overline X=X/Z(X)$. If $b$ centralized $\overline X$,
then $[x,b]\in Z(X)$ and $[x,b]^r=[x,b^r]=1$, a contradiction.
Since $b$ centralizes $Z(X)$, it preserves the commutator form.
By coprime action $[\overline X,b]=C_{\overline X}(b)^\perp$
is nondegenerate, of order $q^{2a}$, say. Its nonzero vectors
have orbits of length $r$. Hence $r\mid q^{2a}-1$ and, since
$q$ and $r$ are odd, $2r$ divides $q^a-1$ or $q^a+1$. Thus
$n\geq q^a\geq2r-1$.

Each noncentral element of $X$ is conjugate to all its central
multiples, and so has $q$ eigenvalues of equal multiplicity.
As nonidentity central elements act as scalars different from $1$,
we obtain
\[
 (2r-1)(1-1/q)\leq n(1-1/q)\leq
 \operatorname{rank}([x,b]-1)\leq 2l\leq 2e\leq r-1,
\]
a contradiction.

Now $Q$ leaves $L=[E,w]$ invariant. Both $C$ and $Q$ preserve
each of the one-dimensional eigenspaces of $w$ on $L$ over
$\overline{\F}_p$. Hence they commute on $L$ and $Q$ has a linear
constituent there. If $t>1$, put $W=L^\perp$ and repeat
\steprefs{2}{3} on $W$ with $C/C_C(W)$ and $Q/C_Q(W)$.
Indeed $C_W(Q)=0$, the orders $d_i$ for $i>1$ are unchanged and
$C$ centralizes $Y^\perp$. Proceeding in decreasing order of the
$e_i$ gives $C\leq C_D(Q)$. By \stepref{1},
$p^e+1=d_1\mid |C|$, as required.
\end{proof}

\section{Proof of the theorem}\label{sec:proof}

\begin{defn}\label{fixsize}
An $A$-composition series of a solvable group $G$ is a series
\[
  1=G_0\lhd G_1\lhd\cdots\lhd G_n=G
\]
of $A$-invariant subgroups with each $G_i/G_{i-1}$ an irreducible $A$-module. We denote by
$\cc(G;A)$ the number of factors on which $A$ acts trivially.
\end{defn}
By \cite[\S2]{fix}, this number is independent of the series and
$\cc(H;A)\leq\cc(G;A)$ for every $A$-invariant section $H$ of $G$.
For any $A$-invariant series \mbox{$1=G_0\lhd G_1\lhd\cdots\lhd G_n=G$}
we have $\cc(G;A)=\sum_{i=1}^n\cc(G_i/G_{i-1};A)$.

Let $A$ be a finite group acting on a nontrivial finite group $G$ of odd order.
Put $h=h(G)$ and $T_i=F_{h-i}(G)$ for $0\leq i\leq h$. Thus
\[
 G=T_0>T_1>\cdots>T_h=1,\qquad F(G/T_i)=T_{i-1}/T_i\quad(1\leq i\leq h).
\]
We adapt the construction in \cite[\S\S2.1, 2.3]{TY}.

\begin{lemma}\label{tower}
For suitable primes $p_i$, $1\leq i\leq h$, there exist $A$-invariant
normal subgroups $S_i$ of $G$ with $T_i<S_i\leq T_{i-1}$ such that
$P_i=S_i/T_i$ is a $p_i$-group. Put $Z_i=[P_i,T_{i-1}]$ and $U_i=P_i/Z_i$. Then
\begin{enumerate}
\item $P_1\leq Z(G/T_1)$ is an irreducible $A$-module.
\item $P_i$ has exponent $p_i$, $P_i'\leq Z_i\leq Z(P_i)$ and
$[P_i,C_{T_{i-1}}(Z_i)]=Z_i$.
\item $U_i$ is an irreducible $(G/T_{i-1})A$-module. If $i>1$, then
$p_i\ne p_{i-1}$ and $[U_i,P_{i-1}]=U_i$, where $P_{i-1}$ acts
on $U_i$ since $[U_i,T_{i-1}]=1$.
\item For $i>1$, $S_{i-1}$ centralizes $P_i'$.
\end{enumerate}
\end{lemma}

\begin{proof}
Choose $S_1$ so that $P_1=S_1/T_1$ is minimal among the nontrivial
$A$-invariant subgroups of the centre of a Sylow subgroup of $G/T_1$.
Then $Z_1=1$ and $U_1=P_1$.

Fix $i$ with $2\leq i\leq h$ and suppose that $S_1,\ldots,S_{i-1}$
have been chosen so that the assertions of the lemma hold up to $i-1$.
Put $Y=G/T_i$, $F=F(Y)=T_{i-1}/T_i$ and $s=p_{i-1}$.
As $P_{i-1}$ is a normal $s$-subgroup of $G/T_{i-1}=Y/F$, we have
$P_{i-1}\leq O_s(Y/F)$.

For some $p\ne s$, $P_{i-1}$ acts nontrivially on $D/\Phi(D)$, where
$D=O_p(F)$. Indeed, $F$ acts trivially on this quotient. Put
$R=O_{s'}(F)$ and $M/F=O_s(Y/F)$. Since
$C_M(R)\cap F=O_s(F)\times Z(R)$, the group $C_M(R)$ has a central
Hall $s'$-subgroup $Z(R)$ and so is nilpotent. Being normal in $Y$,
it lies in $F$. Suppose that $P_{i-1}$ acts trivially on
$D/\Phi(D)$ for every $p\ne s$. Choose an $s$-element $u\in M$
with $1\ne uF\in P_{i-1}$. For each Sylow subgroup $D$ of $R$ we have
$D=C_D(u)\Phi(D)$ by coprime action, and so $D=C_D(u)$.
Thus $u\in C_M(R)\leq F$, a contradiction.

Put $L=S_{i-1}/T_i$ and choose
$Q\in\operatorname{Syl}_s(L)$. Thus $L=FQ$ and $Q$ maps onto $P_{i-1}$. We do not require that $A$ normalize $Q$.
Put $B=[D,Q]$. Since $B\unlhd D$ and $O_{p'}(F)$ centralizes $D$,
$F$ normalizes $B$. As $L\unlhd YA$, every $YA$-conjugate of $Q$ is
$F$-conjugate to $Q$. Hence $B\unlhd YA$.

As $[B,Q]=B\ne1$ by coprime action, we may choose $P\leq B$ minimal
among the normal subgroups of $YA$ on which $Q$ acts nontrivially.
Put $p_i=p$ and let $S_i$ be the inverse image of $P$ in $G$.
Then $P_i=S_i/T_i=P$ and $Z_i=[P,F]=[P,D]<P$ since $1\ne P\unlhd D$
and $D$ is a $p$-group.
Both $Z_i$ and $\Phi(P)$ are proper in $P$ and normal in $YA$, and so $Q$ centralizes
them. Since $D$ normalizes both, $B=[D,Q]$ also centralizes them.
Thus $P'\leq Z_i\leq Z(P)$ and $\Phi(P)\leq Z(P)$. Now
$[x,y]^p=[x^p,y]=1$ for $x,y\in P$. As $p$ is odd, the map
$x\mapsto x^p$ is a homomorphism into $\Phi(P)$. Its kernel is normal in $YA$ and contains $[P,Q]$, on which $Q$
acts nontrivially since $[P,Q,Q]=[P,Q]\ne1$. Thus $P^p=1$ by minimality.

We claim that $Z_i=[P,B]$. Modulo $[P,B]$ we have
$[D,Q,P]=[P,D,Q]=1$, whence $[Q,P,D]=1$ by the three subgroups
lemma. Thus $[P,Q]$ centralizes $D$ modulo $[P,B]$. As
$[P,Q,Q]=[P,Q]\ne1$, the normal closure of $[P,Q]$ in $YA$ is $P$
by minimality. As $D\unlhd YA$, it follows that $[P,D]=[P,B]$.

Since $B\leq C_F(Z_i)$, we have
\[
 Z_i=[P,B]\leq[P,C_F(Z_i)]\leq[P,F]=Z_i.
\]
This proves (b) since $C_F(Z_i)=C_{T_{i-1}}(Z_i)/T_i$.

Since $F$ centralizes $U_i$, $(G/T_{i-1})A$ acts on $U_i$.
As $Q$ centralizes $Z_i$, we have $[P,Q]\not\leq Z_i$.
As $P_{i-1}\unlhd (G/T_{i-1})A$, the normal closure argument gives
$[U_i,P_{i-1}]=U_i$, and so $C_{U_i}(P_{i-1})=0$
by coprime action. Every proper $(G/T_{i-1})A$-submodule of $U_i$ is
centralized by $P_{i-1}$ by minimality of $P$. Hence $U_i$ is irreducible.
Finally $[P,F]\leq Z(P)$, and so $F$ centralizes $P'$, as does $Q$.
Thus $S_{i-1}$ centralizes $P_i'$, proving (d).
\end{proof}

\begin{lemma}\label{transfer}
With the notation of \namedref{Lemma}{tower}, suppose that $A$ is cyclic.
Then for each $0\ne f\in\wt P_i^*$
there is $0\ne v\in U_i^*$ such that
\[
 \min_{x\in G}\ell(C_A(v^x))\geq\min_{x\in G}\ell(C_A(f^x)).
\]
\end{lemma}

\begin{proof}
Regard $f$ as a homomorphism from $P_i$ to $\F_{p_i}^+$. If $f(Z_i)=0$,
take $v=f$. Otherwise put $B=C_{T_{i-1}}(Z_i)\unlhd GA$. By
\namedref[(b)]{Lemma}{tower}, $[P_i,B]=Z_i$, and so we may choose $b\in B$ with
$v=f^b-f\ne0$. Then $v\in U_i^*$ since $B$ centralizes $Z_i$.

Put $\bar B=B/C_B(\wt P_i)$. For $b,c\in B$ we have
$(b-1)(c-1)=0$ on $\wt P_i$, since $B$ centralizes both $Z_i$ and $P_i/Z_i$.
Thus $\bar B$ is elementary abelian and $A$ normalizes $\bar B$.
For each $x\in G$, \namedref{Proposition}{orbit} applied to
$\bar B\rtimes A$ on $\wt P_i^*$ gives $y\in B$ such that
$C_A(f^{xy})=C_A((f^x)^B)\leq C_A(v^x)$.
Indeed, $f^{bx}$ and $f^x$ both belong to $(f^x)^B$ since
$B\unlhd G$. Here and below elements of $G$ act through their
images in the appropriate quotients. The assertion follows.
\end{proof}

\begin{lemma}\label{hh}
Let $L\leq\GL(V)$, where $V$ is a finite-dimensional $\F_p$-space
and $p$ is odd. Suppose $L$ has a normal subgroup of odd order with
cyclic quotient.
If $u\in L$ has order $p$ and $(u-1)^2=0$, then $u\in O_p(L)$.
\end{lemma}
\begin{proof}
The subgroup $L_0=O_{2'}(L)$ has $2$-power index, and so $u\in L_0$.
As $L_0$ is solvable of odd order, \cite[\hyperlink{cite.FT}{Lemma~7.1}]{FT} gives
$u\in O_p(L_0)\leq O_p(L)$.
\end{proof}

\begin{proof}[Proof of the theorem]
We may assume $h=h(G)>0$. Take $P_i=S_i/T_i$, $Z_i$ and $U_i$ as in
\namedref{Lemma}{tower} and put $c_i=\cc(U_i;A)$. As $U_i$ is an
$A$-invariant section of $T_{i-1}/T_i$, we have
\[
 \sum_{i=1}^h c_i\leq \sum_{i=1}^h\cc(T_{i-1}/T_i;A)=\cc(G;A).
\]
Following \cite[\S2.2]{TY}, we consider the stabilizers of the $G$-translates of a linear functional.
Choose $j$ minimal such that some $0\ne v\in\wt P_j^*$ satisfies
\begin{equation*}\tag{$*$}\label{claim}
 \ell(C_A(v^x))+\sum_{i=j+1}^h c_i\geq h-j
 \qquad\text{for every }x\in G.
\end{equation*}
For $j=h$ any nonzero $v$ will do. Having chosen $j$, we may take
$v\in U_j^*$ by \namedref{Lemma}{transfer}.

It suffices to show that $j=1$. Indeed, in this case
\textcolor{blue}{\eqref{claim}} with $x=1$ gives
$h-1\leq\ell(C_A(v))+\sum_{i=2}^h c_i$.
If $C_A(v)<A$, then $\ell(C_A(v))\leq\ell(A)-1$.
Otherwise $0\ne v\in C_{P_1^*}(A)$, and so $[P_1,A]<P_1$ by
\textcolor{blue}{\eqref{dualfixed}}. Since $P_1$ is an irreducible
$A$-module, $[P_1,A]=1$ and hence $c_1=1$.
In either case $\ell(C_A(v))+1\leq\ell(A)+c_1$.
Combining this with \textcolor{blue}{\eqref{claim}} for $j=1$, we obtain
\[
 h(G)\leq\ell(A)+\sum_{i=1}^h c_i\leq\ell(A)+\cc(G;A).
\]

Suppose then that $j>1$. We shall show that $j\geq3$ and that
\eqref{claim} holds at $j-2$. Put $P=P_{j-1}=S_{j-1}/T_{j-1}$,
$p=p_{j-1}$ and $s=p_j$. Let $\bar k$ be the algebraic
closure of $k=\F_s$ and let $V=U_j^*\otimes_k\bar k$. We regard $v$
as an element of $V$. By \namedref[(c)]{Lemma}{tower},
$V$ is a $(G/T_{j-1})A$-module and $[U_j,P]=U_j$.
Thus $C_V(P)=0$ by \textcolor{blue}{\eqref{dualfixed}}.

As $p\ne s$, $V_P$ is completely reducible and we may write
$V_P=V_1\oplus\cdots\oplus V_m$ and $v=v_1+\cdots+v_m$,
where the $V_i$ are the homogeneous components of $V_P$ and $v_i\in V_i$. Renumbering if necessary we may assume that $v_1\ne0$. Recall that $GA$ normalizes $P$ and hence permutes these homogeneous components.

\step{1}{For $x\in G$ put
$
 H_x=\bigcap_{y\in P} C_A(v^{xy}).
$
Then
$\ell(H_x)+\sum_{i=j+1}^h c_i\geq h-j$ and}
\[
 [P,H_x]\leq C_P(V_1^x),\quad
 H_x\leq N_A(V_1^x),\quad v_1^x\in C_{V_1^x}(H_x).
\]
We first verify the additional hypotheses of \namedref{Proposition}{orbit}
when $P$ is nonabelian and $p=3$. In this case $j\geq3$ by
\namedref[(a)]{Lemma}{tower}. Put $X=P/Z(P)$. By
\namedref[(b)]{Lemma}{tower}, $[P,T_{j-2}]=Z_{j-1}\leq Z(P)$,
and so $[X,T_{j-2}]=1$.

Let $Q_0$ be a Sylow $p_{j-2}$-subgroup of $S_{j-2}$ and put
$\widehat Q=Q_0/C_{Q_0}(P)\leq\Aut(P)$.
Since $p_{j-2}\ne p$ by \namedref[(c)]{Lemma}{tower}, $\widehat Q$ is a
$3'$-group of odd order. By \namedref[(d)]{Lemma}{tower}, $Q_0$ centralizes
$P'$, and so $[P',\widehat Q]=1$.

Since $S_{j-2}/T_{j-2}$ is a $p_{j-2}$-group, we have
$S_{j-2}=Q_0T_{j-2}$. As $[X,T_{j-2}]=1$, the images of $S_{j-2}$
and $Q_0$ in $\Aut(X)$ coincide. Since both $S_{j-2}$ and $X$ are
$A$-invariant, $A$ normalizes the image of $\widehat Q$ in $\Aut(X)$.
Moreover, as $Q_0$ maps onto $P_{j-2}$ and $X$ is a quotient of
$U_{j-1}$, \namedref[(c)]{Lemma}{tower} gives $[X,\widehat Q]=X$,
whence $[P,\widehat Q]Z(P)=P$.

We may therefore apply \namedref{Proposition}{orbit} to $P\rtimes A$ on $V$
in all cases. For each $x\in G$ there exists $y\in P$ such that
$H_x=C_A((v^x)^P)=C_A(v^{xy})$. Write $y=gT_{j-1}$ with $g\in S_{j-1}$.
Since $v^{xy}=v^{xg}$, the inequality follows from \eqref{claim} applied to $xg$.

Let $W$ be the $\bar k$-subspace of $V$ spanned by the vectors $v^{xy}$,
$y\in P$. Then $W$ is $P$-invariant and $H_x=C_A(W)$. By complete reducibility
$W=\bigoplus_{r=1}^m(W\cap V_r^x)$, and so $0\ne v_1^x\in W\cap V_1^x$.
As $H_x$ fixes $v_1^x$ and permutes the homogeneous components, it stabilizes
$V_1^x$. For $w\in W$, $u\in P$ and $b\in H_x$, we have
$w^{u^b}=(w^{b^{-1}})^{ub}=(w^u)^b=w^u$, since $w,w^u\in W$.
Thus
\[
 [P,H_x]\leq C_P(W)\leq C_P(W\cap V_1^x)=C_P(V_1^x).
\]
The last equality holds since every nonzero $P$-submodule of the homogeneous
component $V_1^x$ has the same kernel on $P$ as $V_1^x$.

\step{2}{$c_j=0$ and $C_V(A)=0$. Moreover, if $0\ne f\in\wt P^*$ and
$H_x\leq C_A(f^x)$ for every $x\in G$, then equality holds for some $x$.}
Let $f$ be as in the last assertion. By minimality of $j$, \eqref{claim}
fails at $j-1$ for $f$ and some $x\in G$. Thus by \stepref{1},
\[
 h-j\leq\ell(H_x)+\sum_{i=j+1}^h c_i
 \leq\ell(C_A(f^x))+\sum_{i=j}^h c_i<h-j+1.
\]
Hence $H_x=C_A(f^x)$ and $c_j=0$.

Such an $f$ exists. Indeed, $C_P(v)\Phi(P)<P$ since $C_V(P)=0$.
Choose $0\ne f\in\wt P^*$ with $f(C_P(v)\Phi(P)/\Phi(P))=0$.
By the proof of \stepref{1}, $[P,H_x]\leq C_P(v)^x$ for every $x$,
and so $H_x\leq C_A(f^x)$ by \eqref{dualfixed}.
Finally $c_j=0$ gives $[U_j,A]=U_j$ and hence $C_V(A)=0$ by \eqref{dualfixed}.

\step{3}{Let $\theta\in\Irr(P)$ correspond to an irreducible constituent of
$V_1$ and put $D_x=C_A(\theta^x)=N_A(V_1^x)$. Then
$C_{V_1^x}(D_x)=0$ for all $x\in G$ and $\theta$ is nonlinear.}
By \cite[\hyperlink{cite.Isaacs}{Theorem~15.13}]{Isaacs},
$\operatorname{IBr}_s(H)=\Irr(H)$ for every $s'$-group $H$. Fix $x\in G$ and suppose that $0\ne w\in C_{V_1^x}(D_x)$.
Let $T$ be a right transversal for $D_x$ in $A$. Since $D_x=N_A(V_1^x)$,
the vectors $w^t$, $t\in T$, lie in distinct homogeneous components of $V_P$.
As $D_x$ fixes $w$, the sum $\sum_{t\in T}w^t$ is independent of $T$. Thus
$0\ne\sum_{t\in T}w^t\in C_V(A)$, contrary to \stepref{2}.

Since $0\ne v_1^x\in C_{V_1^x}(H_x)$ by \stepref{1}, we have
$H_x<D_x$ for every $x\in G$. If $\theta$ were linear, it
would be nonprincipal since $C_V(P)=0$. As $P$ has exponent $p$, we have
$\Phi(P)=P'\leq\Ker\theta$ and $|\theta(P)|=p$. Hence we may regard
$\theta$ as a nonzero linear functional $f$ on $\wt P$. Thus
$H_x<D_x=C_A(f^x)$ for every $x\in G$, contrary to \stepref{2}.

\step{4}{We have $j\geq3$. For every $x\in G$, the group
$\bar P_x=P/\Ker(\theta^x)$ is extraspecial. Moreover, $Q=P_{j-2}$
acts on $E_x=\bar P_x/Z(\bar P_x)$, preserving the commutator form,
and $C_{E_x}(Q)=0$.}
Since $\theta$ is nonlinear, $P$ is nonabelian and so $j\geq3$ by
\namedref[(a)]{Lemma}{tower}. Put $q=p_{j-2}$ and recall that
$Q=S_{j-2}/T_{j-2}$.

Fix $x\in G$. As $\bar P_x$ has a faithful irreducible character,
$Z(\bar P_x)$ is cyclic. Since $\bar P_x$ is nonabelian of exponent $p$
and of class two, $Z(\bar P_x)=\bar P_x'=\Phi(\bar P_x)$ has order $p$.
Thus $\bar P_x$ is extraspecial. By \stepref{1},
$[P,H_x]\leq C_P(V_1^x)=\Ker(\theta^x)$.

Put $R/\Ker\theta=Z(\bar P_1)$ and $E=P/R$. Then
$R^x/\Ker(\theta^x)=Z(\bar P_x)$, and we identify $E_x$ with $P/R^x$.
By \namedref[(d)]{Lemma}{tower}, $S_{j-2}$ centralizes $P'$
and hence normalizes $R^x=\{y\in P:[y,P]\leq P'\cap\Ker(\theta^x)\}$.
It preserves the commutator form on $E_x$ since
$
 [u^a,w^a]=[u,w]^a=[u,w]
 \quad (u,w\in P,\ a\in S_{j-2}).
$
As $[P,T_{j-2}]=Z_{j-1}\leq Z(P)\leq R^x$, $Q$ acts on $E_x$.
Put $\bar Q_x=Q/C_Q(E_x)$.
Since $[U_{j-1},Q]=U_{j-1}$ by \namedref[(c)]{Lemma}{tower},
we have $[E_x,\bar Q_x]=E_x$ and hence
$C_{E_x}(Q)=C_{E_x}(\bar Q_x)=0$ by coprime action, completing \stepref{4}.

\medskip
For \steprefs{5}{6}, we consider linear constituents of $Q$ over $\overline{\F}_p$.
Let $L_x$ be the image of $N_{GA}(R^x)$ in $\Aut(E_x)$.
Since $G$ has odd order and $GA/G$ is cyclic, $L_x$ has a normal
subgroup of odd order with cyclic quotient. Also $\bar Q_x\unlhd L_x$
since $S_{j-2}\unlhd GA$. Conjugation by $x$ identifies $E$ with $E_x$
and carries $O_p(L_1)$ onto $O_p(L_x)$.

As $D_x$ fixes $\theta^x$, it acts on $\bar P_x$ and centralizes $Z(\bar P_x)$
by faithfulness of the central character. Let $\pi_x:D_x\to L_x$ be the
homomorphism afforded by the action of $D_x$ on $E_x$. Put
$
 J_x=\pi_x^{-1}(O_p(L_x)).
$
Then
$
 H_x\le C_{D_x}(\bar P_x)\le C_{D_x}(E_x)=\Ker\pi_x\le J_x\le C_{D_x}(\bar Q_x)
$
by \stepref{1} and $[O_p(L_x),\bar Q_x]=1$, the latter groups being
normal in $L_x$ and of coprime orders.

\step{5}{If $H_x=J_x$, then $Q$ has a linear constituent on $E_x$
and $|C_{D_x}(\bar Q_x):H_x|$ is composite.}
Here $H_x=\Ker\pi_x=J_x$, and so we may identify $F=D_x/H_x$
with $\pi_x(D_x)$, where $F\cap O_p(L_x)=1$. By \stepref{1},
$M=C_{V_1^x}(H_x)$ is nonzero. Since $D_x$ is abelian and
$[P,H_x]\leq\Ker(\theta^x)$, $M$ is a $\bar k[\bar P_x\rtimes F]$-module. Let $B$ be
the Hall $s'$-subgroup of $F$. Then $C_M(B)=0$, as otherwise the
$s$-group $F/B$ would have a nonzero fixed vector there, contrary to
\stepref{3}.

Let $\chi\in\Irr(\bar P_x\rtimes B)$ correspond to an irreducible
constituent of $M_{\bar P_x\rtimes B}$ as in \stepref{3}.
Regard $\theta^x$ as a character of $\bar P_x$. Since $M\leq V_1^x$
and $C_M(B)=0$, we have
\[
 [\chi_{\bar P_x},\theta^x]>0\qquad\hbox{and}\qquad [\chi_B,1_B]=0.
\]
Since $\theta^x$ is $B$-invariant and $B$ is cyclic, $\theta^x$ extends to
$\bar P_x\rtimes B$ by \cite[\hyperlink{cite.Isaacs}{Corollary~11.22}]{Isaacs}.
Hence $\chi_{\bar P_x}=\theta^x$ by Gallagher's theorem
\cite[\hyperlink{cite.Isaacs}{Corollary~6.17}]{Isaacs} and the linearity of the characters in $\Irr(B)$.

As $\chi_B$ does not contain $\rho_B$, we may apply
\namedref{Lemmas}{change} and~\ref{mixed} with $T=\bar P_x$ and $D=B$.
In case \hyperref[mixed]{(a)}, some $u\in B$ of order $p$ satisfies
$(u-1)^2=0$ on $E_x$. But then \namedref{Lemma}{hh} gives
$u\in B\cap O_p(L_x)=1$, a contradiction.

Thus \namedref[(b)]{Lemma}{mixed} holds. By \stepref{4},
$\bar Q_x$ preserves the commutator form on $E_x$ and $C_{E_x}(\bar Q_x)=0$.
Moreover, $B$ normalizes $\bar Q_x$, which has class at most two and
exponent $q$ by \namedref[(b)]{Lemma}{tower}. Hence \namedref{Lemma}{torus}
gives a linear constituent of $Q$ on $E_x$ and
\[
 p^e+1\mid |C_B(\bar Q_x)|\mid |C_{D_x}(\bar Q_x):H_x|
 \qquad\text{for some }e\geq1.
\]
Since $p^e+1$ is even and greater than two, this proves \stepref{5}.

\step{6}{There is $0\ne\lambda\in\wt Q^*$ such that
$\ell(C_A(\lambda^x))+c_{j-1}\ge\ell(H_x)+2$ for every $x\in G$.}
Choose $0\ne m\in C_{E^*}(O_p(L_1))\le U_{j-1}^*\le\wt P^*$, possible since
$O_p(L_1)$ is a $p$-group. For every $x\in G$, conjugation by $x$
carries $O_p(L_1)$ onto $O_p(L_x)$, and so $m^x\in C_{E_x^*}(O_p(L_x))$.
Hence $H_x\le J_x\le C_A(m^x)$ by the definition of $J_x$. Thus $H_x=J_x$ for some $x$ by \stepref{2}.
By \stepref{5} and conjugacy, $Q$ has a linear constituent on $E$ and hence
one, say $\lambda$, on $E^*$ over $\overline{\F}_p$. Since $C_E(Q)=0$,
$\lambda$ is nonprincipal. Fixing a primitive $q$-th root of unity, we
regard $\lambda$ as a nonzero element of $\wt Q^*$.

Put $Y=U_{j-1}^*\otimes_{\F_p}\overline{\F}_p$ and fix $x\in G$.
Since $Z_{j-1}\leq R^x$, $E_x=P/R^x$ is a quotient of $U_{j-1}$.
Let $W$ be the $\lambda^x$-homogeneous component of
$E_x^*\otimes_{\F_p}\overline{\F}_p\leq Y$. By the choice of $\lambda$
and conjugacy, $W\ne0$. We have
$
 [Q,C_{D_x}(\bar Q_x)]\leq C_Q(E_x)\leq\Ker\lambda^x
$ since
$\bar Q_x=Q/C_Q(E_x)$. 
Hence
$
 H_x\le J_x\le C_{D_x}(\bar Q_x)\le S=C_A(\lambda^x).
$
If $H_x=J_x$, \stepref{5} gives the assertion. Otherwise $H_x<J_x$
and we need only consider $|S:H_x|$ prime. Then $S=J_x\le D_x$.
Since $S\leq D_x$ and $S$ fixes $\lambda^x$, $W$ is $S$-invariant.
As $\pi_x(S)\leq O_p(L_x)$, $S$ acts on $W$ as a $p$-group.
Thus we may choose $0\ne w\in C_W(S)$.

Let $T$ be a right transversal for $S$ in $A$. Since $S=C_A(\lambda^x)$,
the vectors $w^t$, $t\in T$, lie in distinct $Q$-homogeneous components
of the $A$-module $Y$. Hence, as in \stepref{3},
$0\ne\sum_{t\in T}w^t\in C_Y(A)$. Hence $c_{j-1}\geq1$ as in \stepref{2}.
Since $\ell(S)=\ell(H_x)+1$, this proves \stepref{6}.

\step{7}{The choice of $j$ forces $j=1$.}
For every $x\in G$, \steprefs{1}{6} give
\[
 \ell(C_A(\lambda^x))+\sum_{i=j-1}^h c_i
 \ge \ell(H_x)+2+\sum_{i=j+1}^h c_i\ge h-(j-2).
\]
Thus \textcolor{blue}{\eqref{claim}} holds at $j-2$, contrary to the
minimality of $j$. Hence $j=1$, as required.
\end{proof}

\medskip
\Needspace{5\baselineskip}
\noindent\phantomsection\label{ex:sharp}\textbf{Example.} We show that
the bound $h(G)\leq\ell(A)+\cc(G;A)$ in the \hyperref[thm:main]{theorem} is best possible.
Indeed, for each $n\geq2$ and $c\in\{0,1,2\}$ we construct $A$ and $G$ satisfying
the hypotheses of the \hyperref[thm:main]{theorem} with $\pi(A)=\pi(G)=\{3,7\}$ and
\[
 \ell(A)=n,\qquad \cc(G;A)=c,\qquad h(G)=n+c.
\]
Let $G_0$ be $1$, $C_7$ or the nonabelian group of order $21$ according
as $c=0,1$ or $2$, and put $A_0=1$.

Suppose $H=G_{i-1}$ and $A_{i-1}=\langle a\rangle$ have been constructed.
Put $m=|a|$ and let $(r,q)=(3,7)$ or $(7,3)$ according as $i$ is odd or
even. Choose a finite field $K$ of characteristic $r$ containing an element
$\lambda$ of order $q^{v_q(m)+1}$, so that $|\lambda^m|=q$. Let $V$ be the regular
$KH$-module with basis $\{e_x:x\in H\}$. Put $G_i=V\rtimes H$ and
$A_i=\langle b\rangle$, where $b\in\Aut(G_i)$ is given by
$x^b=x^a$ and $e_x^b=\lambda e_{x^a}$ for $x\in H$, extending $K$-linearly on $V$.
Then $b^m$ acts on $V$ as the scalar $\lambda^m$, whence $|b|=mq$
and $C_{G_i}(A_i)=C_H(A_{i-1})$. Since $b^m-1$ is invertible on $V$
and on each $A_i$-invariant section of $V$, we have
$\cc(G_i;A_i)=\cc(H;A_{i-1})=c$.

We have $O_r(H)=1$ since $O_3(G_0)=1$ and, for $i>1$, $F(H)$ is a
$q$-group by induction. Thus $O_r(G_i)=V$ and, as $C_{G_i}(V)=V$,
we get $F(G_i)=V$. Hence $h(G_i)=h(H)+1$. Taking $G=G_n$ and $A=A_n$
gives the required example with $C_G(A)=G_0$. In particular, for $c=0$
we have $C_G(A)=1$ and $h(G)=\ell(A)$. Thus the bound in the \hyperref[cor:main]{corollary}
is also best possible.

\par\medskip
\Needspace{4\baselineskip}
\noindent\textbf{Use of AI tools.}\enspace
We used AI tools to develop and check the proofs, to search
the literature and to draft and revise the manuscript.
We take full responsibility for the paper.

\end{document}